\documentclass[11pt,twoside]{amsart}   

\newif\ifshownotes
\shownotestrue

\newif\ifmathccal
\mathccaltrue

\usepackage[utf8]{inputenc}
\usepackage[T1]{fontenc}
\usepackage{lmodern}
\usepackage[english]{babel}        

\usepackage{amssymb,amsthm,mathtools}  
\IfFileExists{mathabx.sty}{%
  
  \usepackage{mathabx}%
}{\PackageWarningNoLine{main}{mathabx not installed; standard symbols used}}
\usepackage[all]{xy}               
\usepackage{mathrsfs}              
\IfFileExists{bbm.sty}{\usepackage{bbm}}{} 
\usepackage{graphicx}
\usepackage{xcolor}
\usepackage{booktabs}              
\usepackage{placeins}              
\usepackage{enumitem}              
\usepackage{url}

\usepackage[pdfusetitle,pagebackref,colorlinks]{hyperref}
\usepackage{bookmark}
\hypersetup{
  linkcolor={red!70!black},
  citecolor={green!70!black},
  urlcolor={blue!80!black}
}

\theoremstyle{plain}
\newtheorem{theo}{Theorem}[section]
\newtheorem{prop}[theo]{Proposition}
\newtheorem{lem}[theo]{Lemma}

\newtheorem*{theo*}{Theorem}
\newtheorem{theoA}{Theorem}

\theoremstyle{definition}
\newtheorem{defi}[theo]{Definition}

\newtheorem{rema}[theo]{Remark}

\newtheorem*{examp*}{Example}
\newtheorem*{rema*}{Remark}

\numberwithin{equation}{section}

\ifmathccal   
  \IfFileExists{mathabx.sty}{
    \DeclareFontFamily{U}{mathc}{}
    \DeclareFontShape{U}{mathc}{m}{it}{<->s*[1.03] mathc10}{}
    \DeclareMathAlphabet{\mathcal}{U}{mathc}{m}{it}
  }{}
\fi

\newcommand{\bA}{\mathbb{A}}   
 \newcommand{\bF}{\mathbb{F}}  
   
   \newcommand{\bP}{\mathbb{P}}
\newcommand{\bQ}{\mathbb{Q}}   
   
 \newcommand{\bZ}{\mathbb{Z}}

  \newcommand{\cO}{\mathcal{O}}

 \newcommand{\sB}{\mathscr{B}}  
   
   \newcommand{\sL}{\mathscr{L}}

   \newcommand{\sX}{\mathscr{X}}

\DeclareMathOperator{\id}{id}

\DeclareMathOperator{\Gal}{Gal}
\DeclareMathOperator{\Aut}{Aut}

\DeclareMathOperator{\chara}{char}

\DeclareMathOperator{\Pic}{Pic}

\DeclareMathOperator{\PGL}{PGL}

\DeclareFontFamily{U}{wncy}{}
\DeclareFontShape{U}{wncy}{m}{n}{<->wncyr10}{}

\newcommand{\uproman}[1]{\uppercase\expandafter{\romannumeral#1}}

\ifdefined\mathbbm
\else
\fi

\let\stdrightarrow\rightarrow
\let\stdleftarrow\leftarrow
\let\stdleftrightarrow\leftrightarrow

\let\stdtwoheadrightarrow\twoheadrightarrow
\let\stdtwoheadleftarrow\twoheadleftarrow

\DeclareRobustCommand{\stdmapsto}{\DOTSB\mapstochar\stdrightarrow}
\ifdefined\mapsfromchar
  \DeclareRobustCommand{\stdmapsfrom}{\DOTSB\stdleftarrow\mapsfromchar}
\else
  \DeclareRobustCommand{\stdmapsfrom}{\stdleftarrow}
\fi
\DeclareRobustCommand{\stdhookrightarrow}{\DOTSB\lhook\joinrel\stdrightarrow}
\DeclareRobustCommand{\stdhookleftarrow}{\DOTSB\stdleftarrow\joinrel\rhook}
\DeclareRobustCommand{\stdlongrightarrow}{\DOTSB\relbar\joinrel\stdrightarrow}
\DeclareRobustCommand{\stdlongleftarrow}{\DOTSB\stdleftarrow\joinrel\relbar}
\DeclareRobustCommand{\stdlongleftrightarrow}{\DOTSB\stdleftarrow\joinrel\stdrightarrow}
\DeclareRobustCommand{\stdlongmapsto}{\DOTSB\mapstochar\stdlongrightarrow}

\makeatletter
\def\rightarrowfill@{\arrowfill@\relbar\relbar\stdrightarrow}
\def\leftarrowfill@{\arrowfill@\stdleftarrow\relbar\relbar}
\def\leftrightarrowfill@{\arrowfill@\stdleftarrow\relbar\stdrightarrow}
\DeclareRobustCommand\rightarrowfill{$\m@th\smash-\mkern-7mu%
  \cleaders\hbox{$\mkern-2mu\smash-\mkern-2mu$}\hfill
  \mkern-7mu\mathord\stdrightarrow$}
\DeclareRobustCommand\leftarrowfill{$\m@th\mathord\stdleftarrow\mkern-7mu%
  \cleaders\hbox{$\mkern-2mu\smash-\mkern-2mu$}\hfill
  \mkern-7mu\smash-$}
\ifdefined\mathabx@overfill
  \def\overrightarrow{\mathabx@overfill{-\p@}{}\relbar\stdrightarrow}
  \def\overleftarrow{\mathabx@overfill{-\p@}\stdleftarrow\relbar{}}
  \def\overleftrightarrow{\mathabx@overfill{-\p@}\stdleftarrow\relbar\stdrightarrow}
  \def\underrightarrow{\mathabx@underfill{\p@}{}\relbar\stdrightarrow}
  \def\underleftarrow{\mathabx@underfill{\p@}\stdleftarrow\relbar{}}
  \def\underleftrightarrow{\mathabx@underfill{\p@}\stdleftarrow\relbar\stdrightarrow}
\fi
\makeatother

\newcommand{\xyinline}[2]{\mathchoice{#1}{#1}{#2}{#2}}

\DeclareRobustCommand{\to}{\xyinline{\xymatrix@1@=15pt{\ar[r]&}}{\stdrightarrow}}
\DeclareRobustCommand{\rightarrow}{\to}
\DeclareRobustCommand{\gets}{\xyinline{\xymatrix@1@=15pt{&\ar[l]}}{\stdleftarrow}}
\DeclareRobustCommand{\leftarrow}{\gets}

\DeclareRobustCommand{\leftrightarrow}%
  {\xyinline{\xymatrix@1@=15pt{\ar@{<->}[r]&}}{\stdleftrightarrow}}
\DeclareRobustCommand{\mapsto}%
  {\xyinline{\xymatrix@1@=15pt{\ar@{|->}[r]&}}{\stdmapsto}}
\DeclareRobustCommand{\mapslto}%
  {\xyinline{\xymatrix@1@=15pt{&\ar@{|->}[l]}}{\stdmapsfrom}}
\DeclareRobustCommand{\hookrightarrow}%
  {\xyinline{\mkern5mu\xymatrix@1@=15pt{\ar@{^(->}[r]&}}{\stdhookrightarrow}}
\DeclareRobustCommand{\hookleftarrow}%
  {\xyinline{\xymatrix@1@=15pt{&\ar@{_(->}[l]}\mkern5mu}{\stdhookleftarrow}}
\DeclareRobustCommand{\twoheadrightarrow}%
  {\xyinline{\xymatrix@1@=18pt{\ar@{->>}[r]&}}{\stdtwoheadrightarrow}}
\DeclareRobustCommand{\twoheadleftarrow}%
  {\xyinline{\xymatrix@1@=18pt{&\ar@{->>}[l]}}{\stdtwoheadleftarrow}}
\DeclareRobustCommand{\congpf}%
  {\xyinline{\xymatrix@1@=15pt{\ar[r]^-\sim&}}{\stackrel{\sim}{\stdrightarrow}}}

\DeclareRobustCommand{\longrightarrow}%
  {\xyinline{\xymatrix@1@=25pt{\ar[r]&}}{\stdlongrightarrow}}
\DeclareRobustCommand{\longleftarrow}%
  {\xyinline{\xymatrix@1@=25pt{&\ar[l]}}{\stdlongleftarrow}}
\DeclareRobustCommand{\longleftrightarrow}%
  {\xyinline{\xymatrix@1@=25pt{\ar@{<->}[r]&}}{\stdlongleftrightarrow}}
\DeclareRobustCommand{\longmapsto}%
  {\xyinline{\xymatrix@1@=25pt{\ar@{|->}[r]&}}{\stdlongmapsto}}
\DeclareRobustCommand{\longhookrightarrow}%
  {\xyinline{\mkern5mu\xymatrix@1@=25pt{\ar@{^(->}[r]&}}{\stdhookrightarrow}}

\newcommand{\isomor}{\congpf}

\newdimen\xyarrowlength
\newcommand{\xyarrowhelper}[4]{
  \setbox0=\hbox{$\scriptstyle#3$}\setbox2=\hbox{$\scriptstyle#4$}%
  \xyarrowlength=\wd0
  \ifdim\wd2>\xyarrowlength \xyarrowlength=\wd2\fi
  \advance\xyarrowlength by 10pt
  \ifdim\xyarrowlength<15pt \xyarrowlength=15pt\fi
  \if r#2%
    \xymatrix@1@C=\xyarrowlength{\ar#1[r]^-{#3}_-{#4}&}%
  \else
    \xymatrix@1@C=\xyarrowlength{&\ar#1[l]_-{#3}^-{#4}}%
  \fi}

\DeclareRobustCommand{\xhookrightarrow}[2][]%
  {\mkern5mu\xyarrowhelper{@{^(->}}{r}{#2}{#1}}
\DeclareRobustCommand{\xhookleftarrow}[2][]%
  {\xyarrowhelper{@{_(->}}{l}{#2}{#1}\mkern5mu}

\newcommand{\iso}{\cong}

\newcommand{\secref}[1]{\hyperref[#1]{\S\,\ref*{#1}}}

\newcommand{\parhead}[1]{\par\medskip\noindent\textbf{#1:}\ \ignorespaces}

\setlist[enumerate,1]{label=(\roman*),ref=(\roman*),itemsep=0.3em}
\setlist[itemize]{itemsep=0.3em}

\makeatletter
\newcommand{\blfootnote}[1]{%
  \begin{NoHyper}\xdef\@thefnmark{}\@footnotetext{#1}\end{NoHyper}}
\makeatother

\ifshownotes
  \newcommand{\TBC}[1]{\footnote{\textbf{\color{red}TBC:} #1}}
  \newcommand{\MD}[1]{\footnote{\textbf{\color{red}More details:} #1}}
  
\else
  \newcommand{\TBC}[1]{}
  \newcommand{\MD}[1]{}
  
\fi

\begin{document}

\title[Del Pezzo surfaces of degree 1 over finite fields]{Del Pezzo surfaces of degree 1 over finite fields}

\author[L.~Karras]{Luke Karras}
\address{Institut für Algebraische Geometrie, Leibniz Universität Hannover, Welfengarten 1, 30167 Hannover, Germany}
\email{Karras@math.uni-hannover.de}




\begin{abstract}
We give a complete solution to the inverse Galois problem for del Pezzo surfaces of degree 1 over finite fields. 
\end{abstract}

\maketitle

\section{Introduction}

A \emph{del Pezzo surface} over a field $k$ is a smooth projective geometrically integral surface $X$ with ample anticanonical class $-K_X$. The \emph{degree} of a del Pezzo surface is the self-intersection number of the canonical class. In this article, we exclusively deal with del Pezzo surfaces of degree 1 over finite fields.

Let $X$ be a del Pezzo surface of degree 1 over $\bF_q$ and put $\overline{X}=X \otimes \overline{\bF}_q$. The surface $\overline{X}$ is the blow-up of $\bP^2_{\overline{\bF}_q}$ in eight points in general position, and the pullback of the class of a line and the exceptional divisors form a basis of $\Pic(\overline{X})$. We write $N$ for the lattice with basis $E_0,\dots,E_8$ and with Gram matrix ${\rm diag}(1,-1,\dots,-1)$. Moreover, we put $K=(-3,1,\dots,1)$. A \emph{marking} of $\overline{X}$ is an isometry $m\colon N\isomor \Pic(\overline{X})$ taking $K$ to $K_{\overline{X}}$. The group of isometries of $N$ fixing $K$ is isomorphic to the Weyl group $W(E_8)$. 

The Frobenius automorphism $\sigma\in \Gal(\overline{\bF}_q/\bF_q)$, $\sigma(x)=x^q$, acts on $\Pic(\overline{X})$ and this action preserves the intersection form and fixes the canonical class. Under a fixed marking the Frobenius thus corresponds to an element $w\in W(E_8)$. A change of the marking conjugates $w$, so the conjugacy class of $w$ is a well-defined invariant of $X$, called the \emph{type}. To simplify notation we often say that $X$ is of type $w$. Also observe that, since $W(E_8)$ is a Weyl group, two elements are conjugate if and only if the cyclic subgroups they generate are conjugate. So there should be no confusion with these two notions of conjugation. For the numbering of the 112 types we follow Carter \cite{Carter}, which is consistent with our notation in \cite{karras}. 

The inverse Galois problem for del Pezzo surfaces of degree 1 asks which of these 112 types can be realized over a given finite field. For degree at least 2 this question was completely solved for all $q$ by Loughran and Trepalin \cite{trepalin20, LoughranTrepalin20}. We started the classification for degree 1 del Pezzo surfaces over finite fields and obtained a partial result in \cite{karras}. Independently, a partial solution focusing mostly on other types was achieved by Trip \cite{trip}. 

The aim of this article is to complete the classification for the 27 types left open in \cite{karras}. The approach taken here is different from those in the previous articles except that in \cite[Section 5.2]{Loughran19} they also used points on a cuspidal cubic to construct a certain type:

Consider the following cuspidal cubic curves in the projective plane with the parametrization of their smooth points:
\[C_c\colon X^2Z=Y^3-cXY^2, \quad P_c(a)=[1:a:a^3-ca^2],\]
for $a,c\in \overline{\bF}_q$. As we will see, this construction has the advantage that the condition on eight points being in general position becomes a set of linear conditions on the parameters. 
The data of eight points $P_c(a_i)$ on $C_c$ can be summarized in a homomorphism 
\[\varphi\colon N \to \overline{\bF}_q, \quad \varphi(E_0)=c, \quad \varphi(E_i)=a_i,\ \text{for}\ i\geq 1.\]

An \emph{exceptional class} is an element $E\in N$ such that $(E,E)=(E,K)=-1$. Via a marking these classes are in bijection with the 240 $(-1)$-curves on a del Pezzo surface of degree 1. We show that if $\varphi(K)=0$ and $\varphi(E)\ne 0$ for all exceptional classes, then the corresponding points on the cubic are in general position. The blow-up $X_\varphi$ of these points is a del Pezzo surface of degree 1. Let $w\in W(E_8)$. The key observation is that replacing $\varphi$ by $\varphi\circ w$ amounts to changing the marking of $X_\varphi$. On the other hand, the action of the Frobenius replaces $\varphi$ by $\sigma\circ \varphi$. If these two homomorphisms agree, then the surface descends and has type $w$. 

\begin{theoA}\label{Theo A}
    Let $w \in W(E_8)$ and let $\varphi\colon N \to \overline{\bF}_q$ be a homomorphism such that $\varphi(K)=0$ and $\varphi(E)\ne0$ for all exceptional classes $E\in N$. Suppose moreover that 
    \begin{align}
        \varphi(w(D))= \varphi(D)^q \quad \text{for all}\ D \in N.\tag{*}\label{star}
    \end{align}
    Then there exists a del Pezzo surface of degree 1 over $\bF_q$ of type $w$.
\end{theoA}

The number of such homomorphisms can be bounded from below, and under an additional assumption on $w\in W(E_8)$, we obtain the following result. 

\begin{theoA}\label{Theo B}
    Let $w\in W(E_8)$ be such that neither $w$ nor $\tau w$ fixes an exceptional class, where $\tau$ is the unique central involution of $W(E_8)$. Then there are at least $q^6(q^2-60)$ homomorphisms $\varphi\colon N \to \overline{\bF}_q$ satisfying the assumptions of Theorem \ref{Theo A}. In particular, such a $\varphi$ exists for $q \geq 8$. 
\end{theoA}

Finally, Theorems \ref{Theo A} and \ref{Theo B} together with the orbit data computed in \cite{Urabe} yield the existence of the remaining 27 types over $\bF_q$ for $q\geq 8$. For $q=4,5,7$, we provide for each type concrete examples of homomorphisms $\varphi\colon N \to \overline{\bF}_q$ satisfying the assumptions of Theorem \ref{Theo A}. For the types existing over $\bF_3$, we provide examples in terms of equations.

\begin{theoA}\label{Theo C}
     The following holds for the types of a del Pezzo surface of degree 1 over finite fields:
    \begin{enumerate}
        \item Types $42$, $58$, $68$, $69$, $75$, $76$, $77$, $86$, $89$, $96$, $98$, $99$, $104$, $105$, $106$, $107$, $108$, $109$, $110$, and $111$ exist over $\bF_q$ for all $q\geq 3$.
        \item Types $43$, $66$, $84$, $92$, $93$, $100$, and $112$ exist over $\bF_q$ for all $q \geq 4$. 
    \end{enumerate}
\end{theoA}

Together with \cite[Theorem 1.2 and Theorem 1.3]{karras} this completes the solution to the inverse Galois problem for del Pezzo surfaces of degree 1 over finite fields. 

\parhead{Acknowledgments}
I thank Matthias Schütt for his comments on a first draft of this article, in particular for pointing out the connection to \cite{shioda}, which I was not aware of when this work was done.

\parhead{AI disclosure}
The mathematical results of this article were achieved in discussion with Claude Opus 5.5, GPT-6.2 Astra, and GPT-6.3 Astra. The article itself is written by the author. All results were checked by the author, who takes full responsibility for the content.  

\section{Preliminaries}\label{sec: prelim}

We briefly recall a few well-known facts on cuspidal cubic curves and del Pezzo surfaces and fix our notation. The discussion of cuspidal cubic curves is quite short and elementary, so no special background is needed here. Our main reference on del Pezzo surfaces is \cite[Chapter~IV]{manincubic}. For a more detailed treatment and references, we also refer to our previous article \cite{karras}. Throughout, $k$ is an algebraically closed field of arbitrary characteristic. 
 
\subsection{Cuspidal cubic curves}\label{subsec: cusp cubic}

For $c\in k$ let $C_c \subseteq \bP^2_k$ be the cuspidal cubic curve given by $X^2Z=Y^3-cXY^2$. The points on the smooth locus are parametrized by $P_c(a)=[1:a:a^3-ca^2]$ yielding an isomorphism $t\colon C_c^{{\rm sm}} \isomor \bA^1_k$. The unique singular point is $Q=[0:0:1]$. 

The following observation is crucial:

\begin{lem}\label{Lemma parameter sum}
    Let $\Gamma\subseteq \bP^2_k$ be a curve of degree $d$ such that $Q \notin \Gamma$. Then $\Gamma \cap C_c$ is finite, and we have 
    \[\sum_{P \in \Gamma \cap C_c} (\Gamma.C_c)_P t(P)=dc.\]
\end{lem}

\begin{proof}
    Let $G$ be a defining equation of $\Gamma$, i.e.\ $G$ is a homogeneous polynomial of degree $d$. Since $Q \notin \Gamma$, the points of intersection are precisely those which have a parametrization as above and lie on $\Gamma$. So let 
    \[g(T)=G(1,T,T^3-cT^2)\in k[T].\]
    Only the monomial $Z^d$ contributes to the coefficients of $T^{3d}$ and $T^{3d-1}$, so since $G(0,0,1)\ne 0$, we obtain 
    \begin{align*}
        g(T)&=G(0,0,1)(T^3-cT^2)^d+\text{terms of degree}\leq 3d-2\\ 
            &=G(0,0,1)(T^{3d}-dcT^{3d-1})+\text{terms of degree}\leq 3d-2
    \end{align*}

    For a point $P=P_c(a)$, we get for the intersection number $(\Gamma.C_c)_P={\rm ord}_{a}g$. The claim follows now from Vieta’s formula.  
\end{proof}

\begin{rema}\label{remark char 3}
    If $\chara k \ne 3$ the curves $C_c$ are projectively equivalent to the ``classical'' cuspidal cubic curve $C_0$ given by $X^2Z=Y^3$. Indeed, consider the transformation $X'=X$, $Y'=Y-c/3X$, and $Z'=Z+c^2/3Y-c^3/27X$. On the other hand, if the characteristic is 3, then this is not the case: If $P_c(a)$ is a smooth inflection point of $C_c$ with tangent line $L$, we obtain $3a=c$ by the above lemma and so $c=0$. So for $c\ne0$, the curve $C_c$ does not contain any smooth inflection point. If $c=0$, however, then any smooth point is an inflection point since the tangent line $Z-a^3X=0$ at the point $P_0(a)$ intersects the curve only at that point. So if $\chara k\ne 3$, we could restrict ourselves to $C_0$ but would have to treat the characteristic 3 case separately. We found it easier to work with the general family right from the beginning.   
\end{rema}
 
\subsection{Del Pezzo surfaces of degree 1 and their intersection lattice}\label{subsec del pezzo}

Eight distinct points in $\bP^2_k$ are in \emph{general position} if no three of them are collinear, no six of them lie on a conic, and no cubic through all eight points has a singularity at one of them. The blow-up of the projective plane in eight points in general position is a del Pezzo surface of degree 1, and conversely, any del Pezzo surface of degree 1 is isomorphic to such a blow-up. From this description, we obtain a concrete specification of the intersection lattice that we already mentioned in the introduction:

Let $N$ be the lattice with basis $E_0,\dots,E_8$ and bilinear form given by $(E_0,E_0)=1$, $(E_i,E_i)=-1$ for $i\geq 1$ and $(E_i,E_j)=0$ for all $i\ne j$. Let $K = (-3,1,\dots,1)$. Let $X$ be a del Pezzo surface of degree 1. Then there is a lattice isomorphism $N \iso \Pic(X)$ which sends $K$ to $K_X$, $E_0$ to the pullback of $\cO(1)$, and $E_i$ to the exceptional divisors of the blown up points for $i\geq1$. Recall that the exceptional classes are the vectors $E \in N$ satisfying $E^2=(E,K)=-1$. They are in bijection with the 240 roots of $K^\perp\iso E_8(-1)$ and also with the $(-1)$-curves on $X$. Furthermore, the following three groups are isomorphic:

\begin{itemize}
    \item The Weyl group $W(E_8)$
    \item The group of isometries of $N$ fixing $K$
    \item The group of permutations of the $(-1)$-curves preserving the intersection form
\end{itemize}

The group $W(E_8)$ contains a unique central involution. This involution corresponds to the following isometry of $N$:
\begin{align}
    \tau\colon N \to N, \quad D \mapsto -D +2(D,K)K. \label{involution}
\end{align}

The isometry $\tau$ divides the 240 exceptional classes into 120 pairs $\{E,\tau(E)\}$. For later use, let $\varphi\colon N \to k$ be a homomorphism with $\varphi(K)=0$, $\varphi(E_0)=c$, and $\varphi(E_i)=a_i$ for $i\geq 1$. Explicitly, the exceptional classes and their values under the map $\varphi$ can be described as follows:

\begin{equation}\label{eq:exceptional-representatives}
\renewcommand{\arraystretch}{1.25}
\begin{array}{@{}lllc@{}}
 E & \text{Indices} & \varphi(E)\\ \hline
 E_i & 1\le i\le8 & a_i \\
 E_0-E_i-E_j & i<j & c-a_i-a_j \\
 2E_0-\displaystyle\sum_{\ell\notin\{i,j,r\}}E_\ell
   & i<j<r & a_i+a_j+a_r-c \\
 3E_0-2E_i-\displaystyle\sum_{\ell\notin\{i,j\}}E_\ell
   & i<j & a_j-a_i 
\end{array}
\end{equation}
together with $\tau(E)$, for $E$ as above.

\section{Proof of Theorem \ref{Theo A}}\label{sec theo A}

The proof has three main steps: First, we associate to a good homomorphism (to be defined below) a del Pezzo surface of degree 1. This surface comes with a natural marking since it is constructed as a blow-up of the plane and the exceptional divisors of the blown up points correspond to the exceptional classes $E_i$. In \S\ \ref{subsec marking}, we compare the surfaces associated to a good homomorphism $\varphi$ and to $\varphi\circ w$ for $w\in W(E_8)$. This is the second step. Lastly, we show that if a good homomorphism satisfies a further condition, the associated surface, a priori defined over $\overline{\bF}_q$, can be descended to $\bF_q$ and has type $w$.

\subsection{The surface associated to a good homomorphism} \label{subsec surface good hom}

Throughout this subsection, $k$ is an arbitrary algebraically closed field and $N$ denotes the lattice introduced in the previous section. We start with the definition of a good homomorphism.

\begin{defi}\label{defi good hom}
    A homomorphism of groups $\varphi\colon N \to k$ is called \emph{good} if it satisfies
    \begin{enumerate}
        \item $\varphi(K)=0$ and
        \item $\varphi(E)\ne0$ for all exceptional classes $E\in N$.
    \end{enumerate}
\end{defi}

The next proposition shows that a good homomorphism can be used to construct a del Pezzo surface of degree 1. 

\begin{prop}\label{prop blow up good hom}
    Let $\varphi\colon N \to k$ be a good homomorphism. Put $c=\varphi(E_0)$, $a_i=\varphi(E_i)$ for $i\geq 1$ and $p_i=P_c(a_i) \in C_c \subseteq \bP^2_k$. Then the eight points $p_i$ are in general position and hence their blow-up is a del Pezzo surface of degree 1, which we denote by $X_\varphi$. 
\end{prop}

\begin{proof}
    Suppose $\Gamma$ is one of the following three kinds of curves:
    \begin{enumerate}
        \item a line through three of the $p_i$'s,
        \item a conic through six of the $p_i$'s,
        \item a cubic through all $p_i$'s with a singularity at one of them. 
    \end{enumerate}
    We want to show that such a curve $\Gamma$ cannot exist. Certainly, $\Gamma$ does not contain $C_c$ and so by B\'ezout, we get $\sum_{P\in \Gamma \cap C_c}(\Gamma.C_c)_P=3d$, where $d$ is the degree of $\Gamma$. Hence $\Gamma$ meets $C_c$ in no other points than the $p_i$'s, in particular $Q\notin \Gamma$, and we can apply Lemma \ref{Lemma parameter sum}. The equations we obtain from this lemma are precisely those contradicting \eqref{eq:exceptional-representatives}. 
\end{proof}

\begin{rema}
    A very similar construction was used by Shioda \cite{shioda} to construct an infinite family of elliptic curves over $\bQ$ of large rank. If $\chara k\ne 3$, the above proposition follows from \cite[\S2, Remark~(b)]{shioda} via Remark \ref{remark char 3}.
\end{rema}

Let $B_\varphi \subseteq X_\varphi$ be the strict transform of $C_c$ under the blow-up $\pi_\varphi\colon X_\varphi \to \bP^2_k$. Then $\pi_\varphi^*C_c=B_\varphi +\sum_i\pi_\varphi^{-1}(p_i)$ and $\pi_\varphi$ restricts to an isomorphism $\pi_\varphi\vert_{B_\varphi}\colon B_\varphi \isomor C_c$. Since $C_c$ is a degree 3 curve, we obtain $B_\varphi \in |-K_{X_\varphi}|$. For $P\in B_\varphi$ a smooth point, we denote by $t(P)$ the parameter of the corresponding point on $C_c$ under the isomorphism coming from the blow-up. Furthermore, we have a canonical marking 
\[m_\varphi \colon N \to \Pic(X_\varphi),\quad E_i\mapsto \pi_\varphi^{-1}(p_i)\ \text{for}\ i\geq 1\ \text{and}\ E_0 \mapsto \pi_\varphi^*\cO(1).\] 

\begin{prop}\label{prop restriction formula}
    Let $\varphi\colon N \to k$ be a good homomorphism, $D\in N$ and let $A$ be a divisor on $X_\varphi$ representing $m_\varphi(D)$. Assume that the support of $A$ does not contain the cusp of $B_\varphi$. Then the following holds:
    \[\sum_{P \in A\cap B_\varphi} (A.B_\varphi)_Pt(P)=\varphi(D).\]
\end{prop}

\begin{proof}
    The claim certainly holds for the exceptional divisors. Let $\Gamma$ be a plane curve of degree $d$ avoiding the cusp of $C_c$. By Lemma \ref{Lemma parameter sum}, we get \[\sum_{P \in \pi^*_\varphi\Gamma\cap B_\varphi} (\pi^*_\varphi\Gamma.B_\varphi)_Pt(P)=dc.\]
    If $\Gamma$ has multiplicity $r_i$ at the points $p_i$, we have $\Tilde{\Gamma}=\pi_\varphi^*\Gamma-\sum_ir_i\pi_\varphi^{-1}(p_i)$ and we get our result.
\end{proof}

\subsection{Changing the marking} \label{subsec marking}

The goal of this subsection is to relate the surfaces $X_\varphi$ and $X_{\varphi\circ w}$ and their markings for a good homomorphism $\varphi$ and some $w \in W(E_8)$. As before, $N$ is the lattice as defined in \S\ \ref{subsec del pezzo} and $k$ an algebraically closed field. 

\begin{prop}\label{prop chaning marking}
    Let $\varphi\colon N \to k$ be a good homomorphism and $w\in W(E_8)$. Then there is an isomorphism $f\colon X_{\varphi \circ w} \isomor X_\varphi$ which satisfies $f_* \circ m_{\varphi \circ w} = m_\varphi \circ w$. 
\end{prop}

\begin{proof}
    Let $\psi=\varphi\circ w$. Put $c'=\psi(E_0)$ and $a_i'=\psi(E_i)$ for $i\geq 1$. The goal is to show that $X_\varphi$ has a blow-down to the points $P_{c'}(a_i')$ with corresponding marking $m'=m_\varphi\circ w$. Let $E_i' =w(E_i)$. The corresponding curves can be blown down, so we get $\pi'\colon X_\varphi\to \bP^2_k$ and set $p_i'=\pi'(E_i')$. The marking corresponding to this blow-down is $m_\varphi\circ w$. Now $\pi'$ maps $B_\varphi$ birationally to a curve $C'\subseteq \bP^2_k$ of degree 3 which contains the $p'_i$'s as smooth points. Hence this induces an isomorphism $B_\varphi \isomor C'$. In particular, we have an induced parametrization $t$ of the smooth points on $C'$ and Proposition \ref{prop restriction formula} gives us $t(p_i')=a_i'$. The singularity of $C'$ will be denoted by $Q'$. It remains to show that there exists a coordinate change in $\bP^2_k$ such that $P=[1:t(P):t(P)^3-c't(P)^2]$ for all smooth points $P\in C'$. Once this is shown, we get an isomorphism $f\colon X_\psi \isomor X_\varphi$ with $\pi'\circ f=\pi_\psi$. This also satisfies $f_*\circ m_\psi=m_\varphi \circ w$. 

    To prove the claim, first observe that a line $L$ in the plane with $Q'\notin L$ satisfies \[\sum_{P\in L \cap C'}(L.C')_Pt(P)=c'\] by Proposition \ref{prop restriction formula}. For a parameter $a$ put $R(a)$ for the corresponding point on $C'$. The points $Q'$, $R(0)$, and $R(1)$ are not collinear and we choose coordinates such that 
    \[L_X\coloneqq\{X=0\}= \overline{Q'R(0)}, \quad L_Y\coloneqq \{Y=0\}=\overline{Q'R(1)}, \quad L_Z\coloneqq \{Z=0\}=\overline{R(0)R(1)}.\]
    Write $R(a)=[g_0(a):g_1(a):g_2(a)]$. 
    It follows from intersection multiplicities that $g_0$ has degree 1 and a simple root at 0, $g_1$ also has degree 1 and a simple root at 1 and $g_2$ has degree 3 and roots at 0, 1, and $c'-1$. After rescaling, we get
    \[R(a)=[a:a-1:a(a-1)(a-c'+1)].\]
    The coordinate change $X'=X-Y$, $Y'=X$, and $Z'=Z-(c'-1)X$ yields $R(a)=[1:a:a^3-c'a^2]=P_{c'}(a)$ and the proof is finished. 
\end{proof}

\subsection{Descending the surface to \texorpdfstring{$\bF_q$}{F\_q}} \label{subsec descending}

Let $X$ be a variety over $\bF_{q^n}$ and denote by $\sigma$ the Frobenius automorphism generating $\Gal(\bF_{q^n}/\bF_q)$. We denote by $X^\sigma$ the conjugate variety and for a morphism $f\colon X \to Y$ of $\bF_{q^n}$-varieties, we denote by $f^\sigma\colon X^\sigma\to Y^\sigma$ the conjugate morphism. Recall that a descent datum for $X$ is given by an isomorphism $f\colon X^\sigma \isomor X$ of $\bF_{q^n}$-varieties such that $f\circ f^\sigma\circ\dots\circ f^{\sigma^{n-1}}=\id_X$, cf.\ \cite[\S\! 4.4]{poonen}. In this situation there exists a variety $X_0$ over $\bF_q$ such that $X_0\otimes \bF_{q^n}\iso X$. Note that the Frobenius acts on the geometric Picard group $\Pic(X\otimes \overline{\bF}_q)$ in this case via $\sL \mapsto f_*(\sL^\sigma)$. 

Now let $k=\overline{\bF}_q$ and $\varphi\colon N \to k$ be a good homomorphism. Take $n$ large enough such that all values of $\varphi$ lie in some extension $\bF_{q^n}/\bF_q$. The objects $X_\varphi$, $B_\varphi$ and $m_\varphi$ are compatible with conjugation, i.e.\ $X_\varphi^\sigma=X_{\sigma\circ\varphi}$, $B_\varphi^\sigma=B_{\sigma\circ\varphi}$, and $m_\varphi^\sigma=m_{\sigma\circ\varphi}$. We also need the following lemma.

\begin{lem}\label{lemma aut triv}
    Let $\varphi\colon N \to k$ be a good homomorphism and let $\alpha \in \Aut(X_\varphi)$ act trivially on $\Pic(X_\varphi)$. Then $\alpha=\id$. 
\end{lem}

\begin{proof}
    The automorphism $\alpha$ preserves the complete linear system of $m_\varphi(E_0)$ and so $\pi_\varphi\circ\alpha=\gamma\circ\pi_\varphi$ for some $\gamma\in \PGL_3(k)$. Since $\alpha$ also fixes the exceptional curves, we get that $\gamma=\id$ and hence $\alpha=\id$. 
\end{proof}

Next, we can prove Theorem \ref{Theo A}.

\begin{proof}[Proof of Theorem \ref{Theo A}]
    The assumption \eqref{star} precisely yields $\sigma \circ \varphi=\varphi \circ w$ and hence $X_\varphi^\sigma=X_{\varphi\circ w}$. From Proposition \ref{prop chaning marking}, we get an isomorphism $f\colon X_\varphi^\sigma \isomor X_\varphi$. Choose $n$ large enough such that the order of $w$ divides $n$ and $c,a_1,\dots,a_8 \in \bF_{q^n}$. Then $X_\varphi$ is a blow-up of $\bP^2_{\bF_{q^n}}$. Using Lemma \ref{lemma aut triv} and the identity $f_*\circ m^\sigma_\varphi=m_\varphi\circ w$, we obtain that $f\circ f^\sigma\circ\dots\circ f^{\sigma^{n-1}}\colon X_\varphi^{\sigma^n}\isomor X_\varphi$ is the identity. By the discussion above there exists a del Pezzo surface $X_0$ of degree 1 over $\bF_q$ of type $w$. As a last step, we have to ensure that $f$ is actually defined over $\bF_{q^n}$: 
    
    Since all $(-1)$-curves on $X_\varphi$ are defined over $\bF_{q^n}$, $\Gal(\overline{\bF}_{q^n}/\bF_{q^n})$ acts trivially on $\Pic(X_\varphi)$ and on the markings. Hence for $\rho\in\Gal(\overline{\bF}_{q^n}/\bF_{q^n})$ the automorphism $f^{-1}\circ\rho(f)$ acts trivially on $\Pic$, so $\rho(f)=f$ by Lemma~\ref{lemma aut triv}, and $f$ is defined over $\bF_{q^n}$.
\end{proof}

\section{Counting good homomorphisms}\label{sec good hom}

In the previous sections, we saw that the existence of a type over a finite field follows from the existence of a certain homomorphism. The goal of this section is to count the number of such homomorphisms which then leads to a proof of Theorems \ref{Theo B} and \ref{Theo C}.  

\subsection{Proof of Theorem \ref{Theo B}}\label{subsec: Theo B}

Let $k=\overline{\bF}_q$, $w\in W(E_8)$, and $n$ the order of $w$. As in the previous sections $N$ denotes the lattice introduced in \S\! \ref{subsec del pezzo} and $\tau$ the unique central involution of $W(E_8)$. Consider the following set of homomorphisms:
\[\sX(w)\coloneqq \{\varphi\colon N \to k\mid \varphi(K)=0,\ \varphi(w(D))=\varphi(D)^q,\ \text{for all}\ D\in N\}.\]

Next, we construct concrete elements of $\sX(w)$ and show that a certain number of them has to be good. For this let $\theta,\theta^q,\dots,\theta^{q^{n-1}}$ be a normal basis of $\bF_{q^n}/\bF_q$. Moreover, let $\sB\coloneqq \{b\colon N \to \bF_q\mid b(K)=0,\ b\ \text{is a homomorphism}\}$. Obviously, $|\sB|=q^8$ and $b(\tau(E))=-b(E)$ for an exceptional class $E\in N$. For some $b\in \sB$ define
\begin{align}
    \varphi_b\colon N \to k, \quad D \mapsto \sum_{i=0}^{n-1} b(w^{-i}(D))\theta^{q^i} \label{concrete phi}
\end{align}

We make the following observations:

\begin{lem}\label{lem technical concret phi}
    For a map $\varphi_b$ as above, we have:
    \begin{enumerate}
        \item $\varphi_b\in \sX(w)$.
        \item If $D\in N$, then $\varphi_b(D)=0$ if and only if $b(w^i(D))=0$ for all $i\in \bZ$.
        \item If $b\ne b'$, then $\varphi_b\ne \varphi_{b'}$.
    \end{enumerate}
\end{lem}

\begin{proof}
    The claims (ii) and (iii) easily follow from the fact that the $\theta^{q^i}$'s form a basis. Also $\varphi_b$ is obviously a homomorphism and satisfies $\varphi_b(K)=0$. To prove $\varphi_b(w(D))=\varphi_b(D)^q$, observe that the sum in \eqref{concrete phi} can equivalently be taken over all $i \in \bZ/n\bZ$. Putting $i=j+1$, we obtain
    \begin{align*}
        \varphi_b(w(D))&=\sum_{i \in \bZ/n\bZ}b(w^{1-i}(D))\theta^{q^i} = \sum_{j\in \bZ/n\bZ}b(w^{-j}(D))\theta^{q^{j+1}}\\
        &=\left(\sum_{j\in \bZ/n\bZ}b(w^{-j}(D))\theta^{q^j}\right)^q=\varphi_b(D)^q. 
    \end{align*} 
\end{proof}

Before we can prove Theorem \ref{Theo B}, we need one more technical lemma.

\begin{lem}\label{lema second technical}
    Let $E$ and $E' \in N$ be two distinct exceptional classes with $\tau(E)\ne E'$. Then there are exactly $q^6$ elements in $\sB$ with $b(E)=b(E')=0$. 
\end{lem}

\begin{proof}
    Let $x_0,\dots,x_8$ be the coordinate function of $\bF_q^9$. Then the elements of $\sB$ correspond to the zero set of the form $\rho=x_1+\dots+x_8-3x_0$. For an exceptional class $E\in N$, we have $b(E)=\pm \ell_E(b)$, where $\ell_E$ corresponds to one of the following linear forms 
    \[x_i, \quad x_i-x_j, \quad x_0-x_i-x_j, \quad x_0-x_i-x_j-x_k.\]
    Here the indices are considered to be distinct and $\geq 1$. It follows from the assumption that $\rho$, $\ell_E$, and $\ell_{E'}$ are linearly independent and hence their common zero set has $q^6$ elements. 
\end{proof}

Now, we have enough to prove Theorem \ref{Theo B}.

\begin{proof}[Proof of Theorem \ref{Theo B}]
    The group generated by $w$ permutes the 120 pairs $\{E,\tau E\}$ and by assumption no pair is fixed. So we have at most 60 orbits. From each orbit $J$ choose an exceptional class $E_J$ such that $\{E_J,\tau E_J\}\in J$. Then applying Lemma \ref{lema second technical}, we obtain that the set $\sB_J=\{b \in \sB\mid b(E_J)=b(w(E_J))=0\}$ has cardinality $q^6$. It follows now from the second part of Lemma \ref{lem technical concret phi} that $\varphi_b$ can only be not good if $b\in \sB_J$ for some orbit $J$. Hence, by the third part of Lemma \ref{lem technical concret phi}, we obtain that there have to be at least $q^8-60q^6=q^6(q^2-60)$ good $\varphi_b$. 
\end{proof}

\subsection{Proof of Theorem \ref{Theo C}}\label{subsec: Theo C}

It follows from Theorems \ref{Theo A} and \ref{Theo B} that the 27 types exist over $\bF_q$ for $q \geq 8$, since these types satisfy the assumption of the theorem. For the reader's convenience, we have summarized the data in Table \ref{tab:27} below. The notation is the same as in \cite{karras} and the original orbit data comes from \cite{Urabe}. An orbit type corresponding to a type $w$ of the form $a^b$ means that there are $b$ orbits of length $a$. Since there is no orbit of length one for these types, it follows that none of the types fixes an exceptional class. 

To prove existence over $\bF_q$ for $q=4,5,7$, consider $b\in \sB$ defined by 
\[(b(E_0),\dots,b(E_8))\coloneqq (0,1,1,-u,u,-1,-u,-1,u),\]
where $u\in \bF_4\setminus \bF_2$ for $q=4$, and $u=2$ for $q=5$ or 7. On the author's website \cite{karraswebsite}, we provide a small Python script which checks that each $w$-orbit contains an exceptional class $E$ with $b(E)\ne 0$. Then Lemma \ref{lem technical concret phi} and Theorem \ref{Theo A} yield the existence of the desired surfaces. 

For $q=3$ many examples were already provided in the code attached to \cite{karras} which can also be found on the author's website \cite{karraswebsite}. Using additionally that a type exists if and only if its Bertini twist exists, cf.\ \cite{karras}, we only have to prove the existence of type 98 over $\bF_3$. Let $X$ be defined by 
\[w^2+z^3+x^4z+2xy^5=0 \ \text{in}\ \bP_{\bF_3}(1,1,2,3).\]
Then one checks with the code attached to \cite{karras} that this surface has type 98. 

\begin{table}[htbp]
\centering\small
\caption{}\label{tab:27}
\begin{tabular}{rrl@{\qquad\qquad}rrl}
\toprule
$w$ & $\tau w$ & orbit type & $w$ & $\tau w$ & orbit type\\
\midrule
42 & 42 & $2^{6}3^{8}6^{34}$ & 96 & 96 & $4^{3}12^{19}$\\
43 & 93 & $3^{8}4^{18}12^{12}$ & 98 & 98 & $8^{30}$\\
58 & 76 & $4^{5}5^{8}10^{2}20^{8}$ & 99 & 111 & $3^{8}12^{18}$\\
66 & 66 & $2^{2}4^{59}$ & 100 & 100 & $3^{8}6^{36}$\\
68 & 77 & $3^{4}6^{2}8^{9}24^{6}$ & 104 & 109 & $30^{8}$\\
69 & 69 & $3^{4}4^{3}6^{8}12^{14}$ & 105 & 105 & $24^{10}$\\
75 & 75 & $2^{2}4^{2}12^{19}$ & 106 & 106 & $20^{12}$\\
76 & 58 & $4^{5}10^{6}20^{8}$ & 107 & 107 & $12^{20}$\\
77 & 68 & $6^{4}8^{9}24^{6}$ & 108 & 89 & $6^{1}18^{13}$\\
84 & 112 & $3^{80}$ & 109 & 104 & $15^{16}$\\
86 & 110 & $5^{48}$ & 110 & 86 & $10^{24}$\\
89 & 108 & $3^{2}9^{26}$ & 111 & 99 & $6^{4}12^{18}$\\
92 & 92 & $4^{60}$ & 112 & 84 & $6^{40}$\\
93 & 43 & $4^{18}6^{4}12^{12}$ & & & \\
\bottomrule
\end{tabular}
\end{table}

\FloatBarrier

\bibliographystyle{amsplain}
\bibliography{bibliography}

\end{document}